\documentclass[11pt]{article}
\usepackage[a4paper,hmargin=24mm,vmargin=22.5mm]{geometry}
\usepackage{amsmath,amssymb,amsthm}
\usepackage[hidelinks]{hyperref}
\hypersetup{pdftitle={Counterexamples to the complex illumination conjectures}}
\newtheorem{theorem}{Theorem}
\newtheorem{lemma}[theorem]{Lemma}
\newtheorem{proposition}[theorem]{Proposition}
\theoremstyle{remark}
\newtheorem*{remark}{Remark}
\newcommand{\C}{\mathbb C}
\newcommand{\R}{\mathbb R}
\newcommand{\T}{\mathbb T}
\DeclareMathOperator{\ill}{ill}
\DeclareMathOperator{\conv}{conv}
\DeclareMathOperator{\intr}{int}
\newcommand{\Rea}{\operatorname{Re}}
\title{Counterexamples to the complex illumination conjectures}
\author{Alon Schejter}
\date{}
\begin{document}
\makeatletter
\begin{center}
{\Large\bfseries\@title\par}
\ifx\@author\@empty\else\medskip\@author\par\fi
\author{Alon Schejter}
\end{center}
\makeatother
\begin{abstract}
Rotem, Schejter and Slomka conjectured that the polydisc maximizes both
the illumination number and the fractional illumination number among
complex convex bodies of a given dimension. We construct a body
\(K\subset\mathbb{C}^2\) whose fractional illumination number is \(9/2\),
whereas that of the bidisc is \(4\). The products \(K\times D^{n-2}\)
give counterexamples to the conjectured illumination bound in every
dimension \(n\ge4\). Each requires at least \(9\cdot2^{n-2}-4\)
directions, compared with \(2^{n+1}-1\) for the polydisc \(D^n\).
In particular, \(K\times D^2\) requires at least \(32\) directions
in dimension four, where \(31\) suffice for the polydisc.
\end{abstract}

\section{Introduction}

Hadwiger's covering conjecture asserts that every convex body \(L\subset\R^q\)
can be covered by at most \(2^q\) translates of its interior, with equality
precisely for affine images of the cube \cite{Hadwiger,RSS}.

Boltyanski \cite{Boltyanski} showed that the least number of translates
of \(\intr L\) needed to cover \(L\) equals its illumination number
\(\ill(L)\), the least number of directions needed to illuminate
\(\partial L\). Here a direction \(u\) illuminates \(x\in\partial L\)
if \(x+tu\in\intr L\) for some \(t>0\). The conjecture has been proved
for many classes of convex bodies \cite[Section~1.1]{RSS}.

For arbitrary convex bodies in \(\R^q\), the bound
\(O(4^q\sqrt q\log q)\) of Erd\H{o}s and Rogers \cite{ER} stood for
several decades. Huang, Slomka, Tkocz and Vritsiou \cite{Huang} improved
it using thin-shell estimates, and Campos, van Hintum, Morris and Tiba
\cite{Campos} obtained a further improvement using estimates for
Bourgain's slicing problem.

A connection with fractional illumination has since led to a bound with
the conjectured exponential base \(2\). In Nasz\'odi's formulation
\cite{Naszodi}, one assigns mass to illuminating directions. Writing
\[
 A_L(x)=\{u\in\R^q:x+tu\in\intr L\text{ for some }t>0\},
\]
we say that a finite positive Borel measure \(\nu\) illuminates \(L\)
fractionally if \(\nu(A_L(x))\ge1\) for every \(x\in\partial L\).
The fractional illumination number \(\ill^*(L)\) is the infimum of the
masses of such measures. In particular, \(\ill^*(L)\le\ill(L)\), as one
sees by assigning unit mass to each member of an illuminating set.
For centrally symmetric bodies, Nasz\'odi proved \(\ill^*(L)\le2^q\),
and Artstein-Avidan and Slomka \cite{Weighted} characterized the
parallelotopes as the cases of equality. Gorodzha \cite{Gorodzha}
established both conclusions for arbitrary convex bodies and, by passing
from fractional covers to finite covers \cite{Greedy,Gorodzha}, obtained
\(\ill(L)\le 2^q(q\log q+q\log\log q+O(q))\).

A complex convex body is a convex body \(L\subset\C^n\) invariant under multiplication
by \(e^{i\theta}\) for every \(\theta\in\R\). Its real dimension is \(2n\),
so the real fractional bound gives \(\ill^*(L)\le4^n\).
Rotem, Schejter and Slomka \cite{RSS} proposed a sharper bound reflecting
the complex symmetry. For the polydisc, with \(D=\{z\in\C:|z|\le1\}\),
they computed
\[
 \ill(D^n)=2^{n+1}-1,\qquad \ill^*(D^n)=2^n,
\]
and conjectured that, among complex convex bodies in \(\C^n\), the
polydisc uniquely maximizes each of \(\ill\) and \(\ill^*\), up to
invertible complex-affine transformations \cite[Conjectures 1.1 and 1.2]{RSS}.
The two values coincide for the real cube but differ for the polydisc,
and the two complex illumination conjectures are incomparable.

The proposed bounds hold for complex zonoids \cite{RSS} and for complex
\(1\)-symmetric bodies \cite{Symmetric}. The latter are invariant under
coordinate permutations and independent rotations of the coordinates.
Within this class, every \(L\) that is affinely inequivalent over \(\C\)
to the polydisc satisfies \(\ill(L)\le2^{n+1}-2\) for \(n\ge2\) and
\(\ill^*(L)<2^n\) for \(n\ge3\).

In \(\C^2\), seven directions suffice to illuminate every complex convex
body \cite{Seven}, so the bidisc attains the conjectured maximum for the
illumination number. For fractional illumination, the proposed equality characterization already fails, since the complex \(\ell_1^2\) unit ball has the same fractional illumination
number as the bidisc, although the two are affinely inequivalent
\cite{Families}. We show that the bidisc also fails to maximize the
fractional illumination number. Our example is the convex hull of three
discs, and its product with a polydisc exceeds the conjectured upper
bound for the illumination number in every complex dimension \(n\ge4\).

\begin{samepage}
\begin{theorem}\label{thm:main}
Let \(\omega=e^{2\pi i/3}\), \(v_j=(\omega^j,\omega^{-j})\) for \(j=0,1,2\),
and
\[
 K=\conv\bigl(Dv_0\cup Dv_1\cup Dv_2\bigr)\subset\C^2.
\]
Then \(\ill^*(K)=9/2\).
For every \(m\ge1\),
\[
 \ill^*(K\times D^m)=\tfrac92\,2^m,\qquad
 \ill(K\times D^m)\ge 9\cdot2^m-4.
\]
\end{theorem}
\end{samepage}

The fractional bound therefore fails in every complex dimension \(n\ge2\).
For the illumination number, the first counterexample in this family is
\(K\times D^2\subset\C^4\). Both conclusions rest on a property of the
three circles bounding the generating discs of \(K\). A single direction
can illuminate arcs of total length at most \(4\pi/3\), and rotations of
the differences \(v_k-v_j\) attain this bound.

\section{Illumination on the three circles}

Write \(\T=\R/(2\pi\mathbb Z)\) and let \(C_j=\{e^{i\theta}v_j:\theta\in\T\}\)
be the boundary circle of the disc \(Dv_j\). Then
\(K=\conv(C_0\cup C_1\cup C_2)\). Since \(v_0,v_1\) are complex-linearly
independent, \(K\) contains the open neighborhood
\(\{a v_0+b v_1:|a|+|b|<1\}\) of the origin. Moreover, multiplication
by \(e^{i\theta}\) preserves each generating disc and hence \(K\), so
\(K\) is a complex convex body. All three circles lie on \(\partial K\), since their points have both coordinates of modulus one, and \(K\subset D^2\).

For \(u\in\C^2\), let \(E_j(u)\) consist of the angles \(\theta\in\T\)
for which \(u\) illuminates \(e^{i\theta}v_j\), and denote its angular
length by \(|E_j(u)|\).

\begin{lemma}\label{lem:arcs}
For every \(u\in\C^2\),
\[
 |E_0(u)|+|E_1(u)|+|E_2(u)|\le4\pi/3.
\]
\end{lemma}
\begin{proof}
If either coordinate of \(u=(u_1,u_2)\) vanishes, a ray in direction
\(u\) from any of the three circles keeps that coordinate on \(\partial D\).
Since \(K\subset D^2\), all three sets \(E_j(u)\) are then empty.

Otherwise, choose a nonzero complex-linear functional \(f\) with
\(f(u)=0\), normalized by \(\max_j|f(v_j)|=1\). The normalization
gives \(|f|\le1\) on the generating discs and hence on \(K\), with
strict inequality in the interior because \(f\) is open. Now choose
\(k\) with \(|f(v_k)|=1\). Along any ray from \(C_k\) in direction
\(u\), we have
\[
 |f(e^{i\theta}v_k+tu)|=|f(v_k)|=1
 \qquad(\theta\in\T,\ t>0).
\]
No such ray can enter \(\intr K\), and consequently \(E_k(u)=\varnothing\).

On either of the other two circles, \(\theta\in E_j(u)\) requires
both coordinates of \(e^{i\theta}v_j+tu\) to have modulus less than one
for some \(t>0\). Squaring the two moduli yields
\[
 \Rea(e^{-i\theta}\omega^{-j}u_1)<0,\qquad
 \Rea(e^{-i\theta}\omega^{j}u_2)<0.
\]
As conditions on \(\theta\), these define two open semicircles whose
centers differ by \(\arg(u_2/u_1)+4\pi j/3\) modulo \(2\pi\).
Writing \(\rho\) for circular distance on \(\T\) and using
\(4\pi j/3\equiv-2\pi j/3\pmod{2\pi}\), we find that the distance
between their centers is
\[
 \delta_j=\rho\bigl(\arg(u_2/u_1),2\pi j/3\bigr).
\]
The semicircles overlap in length \(\pi-\delta_j\), so
\(|E_j(u)|\le\pi-\delta_j\). For the two indices \(j,l\) different
from \(k\), the triangle inequality gives
\(\delta_j+\delta_l\ge\rho(2\pi j/3,2\pi l/3)=2\pi/3\).
Since \(E_k(u)\) is empty, the total length is at most
\(2\pi-(\delta_j+\delta_l)\le4\pi/3\).
\end{proof}

Let \(\mu\) be the probability measure that assigns mass \(1/3\) uniformly
to each circle \(C_j\). By Lemma~\ref{lem:arcs},
\begin{equation}\label{eq:mass}
 \mu\{x:u\in A_K(x)\}=\frac1{6\pi}\sum_{j=0}^2 |E_j(u)|\le\frac29.
\end{equation}
Now let \(\nu\) be any measure that illuminates \(K\) fractionally.
Integrating \(\nu(A_K(x))\ge1\) against \(\mu\), we obtain
\[
 1\le \int_{\partial K}\nu(A_K(x))\,d\mu(x)
   =\int_{\C^2}\mu\{x:u\in A_K(x)\}\,d\nu(u)
   \le \tfrac29\,\nu(\C^2),
\]
where the last inequality follows from \eqref{eq:mass}.
Tonelli's theorem applies because the set of pairs \((x,u)\) for which
\(u\) illuminates \(x\) is open in \(\partial K\times\C^2\).
Indeed, if \(x+tu\in\intr K\) for some \(t>0\), the same \(t\) works
for all sufficiently nearby pairs. Thus \(\nu(\C^2)\ge 9/2\).
Taking the infimum over all fractional illuminating measures \(\nu\)
for \(K\) gives \(\ill^*(K)\ge 9/2\).

To attain this mass, we use rotations of the three differences
\(v_k-v_j\). Fix distinct indices \(j,k,l\) and put
\(u=e^{i\alpha}(v_k-v_j)\). The identity \(v_0+v_1+v_2=0\) gives
\(v_k-v_j=-2v_j-v_l\), so a step from \(C_j\) in direction \(u\) takes
the form
\[
 e^{i\theta}v_j+tu=(e^{i\theta}-2te^{i\alpha})v_j-te^{i\alpha}v_l .
\]
The sum of the moduli of the coefficients on the right is
\(h(t)=|e^{i\theta}-2te^{i\alpha}|+t\). Since \(h(0)=1\) and
\(h'(0+)=1-2\cos(\alpha-\theta)\), the condition
\(\cos(\alpha-\theta)>1/2\) gives \(h(t)<1\) for all sufficiently small
\(t>0\). For such \(t\) the point lies in the open set
\(\{a v_j+b v_l:|a|+|b|<1\}\subset K\). Thus \(u\) illuminates an
open arc of radius \(\pi/3\) centered at angle \(\alpha\) on \(C_j\).
Interchanging \(j\) and \(k\) gives an arc of the same radius centered
at \(\alpha+\pi\) on \(C_k\).

Choose one of the three unordered pairs uniformly and choose
\(\alpha\) independently and uniformly on \(\T\). Let \(P\) be the law
of \(e^{i\alpha}(v_k-v_j)\), with either ordering fixed for each pair.
Fix \(x\in C_j\). Two of the three pairs contain \(j\). Conditional on either of these pairs, the arc just found covers
\(x\) with probability \((2\pi/3)/(2\pi)=1/3\). It follows that
\(P(A_K(x))\ge(2/3)(1/3)=2/9\) on all three circles.

Since \(K=\conv(C_0\cup C_1\cup C_2)\), every extreme point of \(K\)
lies on one of the three circles. It therefore suffices to illuminate
these circles fractionally \cite[Lemma~2.1 and proof of Lemma~3.6]{RSS}.
The measure \((9/2)P\) does so, giving \(\ill^*(K)=9/2\).

\begin{remark}
The same arcs give \(5\le\ill(K)\le6\). The lower bound follows
from \(\ill(K)\ge\lceil\ill^*(K)\rceil\). For the upper bound, put
\(d_j=v_{j+1}-v_j\), with indices taken modulo three, and use the six
directions \(d_j,id_j\), \(j=0,1,2\). On \(C_j\), the four directions
\(d_j,id_j,d_{j-1},id_{j-1}\) illuminate arcs centered at
\(0,\pi/2,\pi,3\pi/2\), respectively. Every angle lies within
\(\pi/4\) of one of these centers, whereas each arc has radius
\(\pi/3\). Thus the six directions illuminate every extreme point of \(K\)
and hence all of \(K\) by \cite[Lemma~2.1]{RSS}.
\end{remark}

\section{Products with the polydisc}

For convex bodies \(L\) and \(M\), the illumination number of \(L\times M\)
can be strictly smaller than \(\ill(L)\ill(M)\) \cite{BM}, \cite[Remark~2.8]{RSS}.
Artstein-Avidan and Raz obtained a product identity and a lower bound
for covering by translates \cite[Propositions~16 and~19]{AR}.
The corresponding statements for illumination are as follows.

\begin{proposition}\label{prop:product}
For convex bodies \(L\subset\R^a\) and \(M\subset\R^b\),
\[
 \ill(L\times M)\ge\ill^*(L)\ill(M),\qquad
 \ill^*(L\times M)=\ill^*(L)\ill^*(M).
\]
\end{proposition}
\begin{proof}
We use the identities \(\ill(B)=N(B,\intr B)\) and
\(\ill^*(B)=N^*(B,\intr B)\) \cite{Boltyanski}, \cite[Theorem~1.2]{CoverIll}
and apply the slicing argument of \cite[Proposition~19]{AR} directly to
translates of the interior. Write \(U=\intr L\) and \(V=\intr M\), so
\(\intr(L\times M)=U\times V\).

Let \(\mu\) be a fractional cover of \(L\times M\) by translates of
\(U\times V\), and define \(\nu(E)=\mu(E\times\R^b)\) for every
Borel set \(E\subseteq\R^a\). For each \(x\in L\), the
measure \(E\mapsto\mu((x-U)\times E)\) covers \(M\) fractionally by
translates of \(V\), since
\[
 \mu((x-U)\times(y-V))\ge1\qquad(y\in M).
\]
Its mass is therefore \(\nu(x-U)\ge\ill^*(M)\). Thus
\(\nu/\ill^*(M)\) covers \(L\) fractionally by translates of \(U\),
giving \(\mu(\R^{a+b})\ge\ill^*(L)\ill^*(M)\).
Conversely, the product of fractional covers of the two factors covers
\(L\times M\) with the product of their masses. Taking infima gives
the fractional identity.

When \(\mu\) counts the translates in a finite cover, \(\nu(x-U)\)
counts the translates whose first factor contains \(x\). Their second
factors cover \(M\), so
\(\nu(x-U)\ge\ill(M)\). Now \(\nu/\ill(M)\) covers \(L\) fractionally,
giving the first inequality.
\end{proof}

Applying Proposition~\ref{prop:product} with \(L=K\) and \(M=D^m\) gives
\[
 \ill^*(K\times D^m)=\tfrac92\,2^m,\qquad
 \ill(K\times D^m)\ge
 \left\lceil\tfrac92(2^{m+1}-1)\right\rceil=9\cdot2^m-4 .
\]
Since \((9\cdot2^m-4)-(2^{m+3}-1)=2^m-3\), this proves
Theorem~\ref{thm:main}. In particular,
\(\ill(K\times D^2)\ge32>31=\ill(D^4)\).

\end{document}